\pdfoutput=1
\documentclass[10pt,letterpaper]{amsart}
\usepackage[T1]{fontenc}
\usepackage{lmodern,amssymb}
\usepackage[hidelinks,bookmarksnumbered,pdfdisplaydoctitle]{hyperref}
\hypersetup{
  pdftitle={Small doubling in nilpotent groups of bounded exponent},
  pdfauthor={Kanav Agrawal},
  pdfsubject={Coset covers for sets of small doubling in nilpotent groups},
  pdfkeywords={Small doubling, approximate groups, nilpotent groups, commuting probability}
}
\newtheorem{theorem}{Theorem}[section]
\newtheorem{lemma}[theorem]{Lemma}
\newtheorem{prop}[theorem]{Proposition}
\newtheorem{cor}[theorem]{Corollary}
\theoremstyle{definition}
\newtheorem{example}[theorem]{Example}
\numberwithin{equation}{section}
\newcommand{\NL}{N_{\mathrm L}}
\newcommand{\NR}{N_{\mathrm R}}
\newcommand{\E}{\mathbb E}
\newcommand{\F}{\mathbb F}
\newcommand{\Z}{\mathbb Z}
\newcommand{\im}{\operatorname{im}}
\newcommand{\cl}{\operatorname{cl}}
\newcommand{\srk}{\operatorname{srk}}
\newcommand{\ark}{\operatorname{ark}}
\newcommand{\vol}{\mathcal V}
\newcommand{\doi}[2]{\href{https://doi.org/#1}{#2}}
\newcommand{\arxiv}[1]{\href{https://arxiv.org/abs/#1}{arXiv:#1}}

\begin{document}

\title[Small doubling in nilpotent groups]{Small doubling in nilpotent groups\\ of bounded exponent}
\author{Kanav Agrawal}
\email{\href{mailto:kanavagrawal.math@gmail.com}{kanavagrawal.math@gmail.com}}

\begin{abstract}
Let $A$ be a finite nonempty subset of a group of nilpotency class at most $s$
and exponent dividing $m$. If $|A^2|\le K|A|$, a single subgroup of order at
most $|A|$ covers $A$ by at most $(2K)^{O(m^3s2^{s-1})}$ cosets on each side.
We use the theorem of Gowers, Green, Manners and Tao both in the abelian
case and on the last central term at each induction step. A weighted
estimate for biadditive maps controls the index and the central kernel
when lifting a cover. The argument transfers any abelian covering exponent
and also applies to pairs of sets with small product.
\end{abstract}
\maketitle

\section{Introduction}\label{sec:intro}

A finite nonempty set $A$ in a group has \emph{$K$-small doubling} if
$|A^2|\le K|A|$, where $A^2=\{xy:x,y\in A\}$. How many cosets of a
subgroup of order at most $|A|$ suffice to cover $A$? In abelian groups
of bounded exponent, Katalin Marton conjectured a polynomial bound in $K$.
Ruzsa recorded the conjecture in 1999 \cite[p.~325]{Ruzsa}, allowing the
degree to depend on the exponent. Gowers, Green, Manners and Tao (GGMT)
proved it first in characteristic two \cite{GGMT2} and then for arbitrary
bounded torsion \cite{GGMT}. We state the part of their theorem used here.

\begin{theorem}[GGMT, {\cite[Theorem~1.1]{GGMT}}]\label{thm:ggmt}
Let $L$ be an abelian group with $mL=0$, where $m\ge2$. If $S\subseteq L$
is finite and nonempty and $|S+S|\le k|S|$, there is a subgroup $W\le L$ of
order at most $|S|$ such that $S$ is covered by at most $(2k)^{C_0m^3}$
translates of $W$. Here $C_0$ is absolute.
\end{theorem}

For $H\le G$, let $\NL(A,H)$ and $\NR(A,H)$ count the cosets $xH$
and $Hx$ meeting $A$, respectively. Exponent dividing $m$ means that
$g^m=1$ for every $g\in G$. Throughout, $s\ge1$ and $m\ge2$ are
integers, and $p_m$ denotes the largest prime divisor of $m$.

\begin{theorem}[Small doubling]\label{thm:main}
Let $G$ have nilpotency class at most $s$ and exponent dividing $m$.
Suppose that $A\subseteq G$ is finite and nonempty and $|A^2|\le K|A|$.
There is a finite subgroup $H\le G$ such that
\[
  |H|\le |A|,\qquad
  \max\{\NL(A,H),\NR(A,H)\}\le (2K)^d,\qquad
  d=Cm^3s2^{s-1},
\]
where $C$ is absolute. For $K\ge3/2$ the bound is $K^d$.
For $1\le K<3/2$ at most $p_m$ cosets suffice on each side, and one
suffices if the order bound is relaxed to $|H|\le K|A|$.
\end{theorem}

The same subgroup works on both sides for arbitrary $A$. No relation
between the primes dividing $m$ and the class is required. The result
also applies to finite $K$-approximate subgroups and to sets with
$|A^3|\le K|A|$, since $A^3$ contains a translate of $A^2$.

\subsection{The dependence on the abelian theorem}

For fixed $m$, call $\alpha$ an \emph{abelian covering exponent} if
Theorem~\ref{thm:ggmt} holds with $\alpha$ in place of $C_0m^3$ for all
$k\ge1$. We take $\alpha\ge\max\{6,\log_2m\}$, increasing it if necessary.
The following form separates the dependence on $m$ from that on $s$.

\begin{theorem}[Transfer to small products]\label{thm:transfer}
Let $G,m,s$ be as in Theorem~\ref{thm:main}, and let $\alpha$ be an
abelian covering exponent as above. For finite nonempty $A,B\subseteq G$
with $|AB|\le K\sqrt{|A||B|}$, there is a subgroup $H\le G$ satisfying
\begin{equation}\label{eq:transfer}
 |H|\le\min\{|A|,|B|\},\qquad
 \max\{\NL(A,H),\NR(B,H)\}\le(2K)^d,
\end{equation}
where $d=C_1\alpha s2^{s-1}$ and $C_1$ is absolute.
The last bound can be replaced by $K^d$ for
$K\ge\sqrt2$, and by $p_m K^d$ for every $K\ge1$.
\end{theorem}

Taking $B=A$ and using GGMT gives the polynomial bound of
Theorem~\ref{thm:main}. Section~\ref{sec:small} determines the exact worst
case near $K=1$ for both the one-set and the two-set problems. In particular,
a constant factor is necessary in a uniform bound with $|H|\le|A|$.

\begin{cor}[Using the abelian estimate of Correia]\label{cor:log}
Assuming the abelian covering bound in the preprint \cite{Correia}, one
can take $d=C_2s2^{s-1}\log_2m$ in both theorems. For fixed $s$ the order
of growth in $m$ is best possible for a bound of the form $(2K)^d$.
\end{cor}
\begin{proof}
With $L=\lceil\log_2m\rceil$, the bound stated in \cite{Correia} is at most
$m k^{188L-72}$ for sum doubling at most $k$. This is bounded by
$(2k)^{189L}$, so Theorem~\ref{thm:transfer} applies.
For the lower bound use the interval example of \cite{Correia}. In
$\Z/m\Z$ let $A=\{0,\ldots,n-1\}$ with $n=\lfloor\sqrt m\rfloor$.
Its doubling is less than two. A subgroup of order $h\le n$ has step
$m/h\ge n$, so each coset contains at most one point of $A$.
Thus $4^d\ge n$, even in the abelian case.
\end{proof}

\subsection{Why lifting a cover takes two steps}

Suppose that $G$ is finite and $Z=\gamma_s(G)$ is the last term under
consideration in its lower central series. The quotient $G/Z$ has class at
most $s-1$. If a subgroup $P$ covers the image of $A$ efficiently, its full
preimage $E$ gives the same coset count upstairs. Its order, however, is
$|P||Z|$. Nothing in the quotient estimate bounds $|Z|$ in terms of the
fibres of $A$.

For example, take the group of triples $(x,y,z)$ over $\F_p^n$ with product
\[
 (x,y,z)(x',y',z')=(x+x',y+y',z+z'+x\cdot y'),
\]
where the dot denotes coordinatewise multiplication and $p$ is odd.
Here $Z=[G,G]=\{(0,0,z)\}$. The subgroup $A=\{(x,0,0)\}$ has doubling one.
Its image is already a subgroup, yet lifting that image multiplies its
order by $p^n$. The set itself shows that no such enlargement is necessary.

The proof starts with Tao's reduction to an approximate subgroup
\cite[Theorem~4.6]{Tao}. After squaring it we have a symmetric set $S$
whose short products remain controlled on passing to subgroups and
quotients. This lets us make two distinct uses of the class hypothesis.

\smallskip
\noindent\textit{First quotient.}
Induction in $G/Z$ gives $P$. At the same time we apply GGMT directly to
$S\cap Z$, obtaining a subgroup $W$ of order at most $|S\cap Z|$.
Commutators of suitable lifts land in a short product of $S$ inside $Z$.
The GGMT cover then forces a positive proportion of these commutators
to vanish modulo $W$. This is the step at which the abelian theorem
enters every nonabelian stage.

\smallskip
\noindent\textit{Second quotient.}
Sections~\ref{sec:bilinear} and~\ref{sec:class} turn this proportion into
subgroups $W\le W'\le Z$ and $W'\le F\le E$ for which $F/W'$ has class
at most $s-1$. We apply induction to the image of $S\cap F$ in $F/W'$.
This time the kernel $W'$ is controlled. The index $[E:F]$ increases
the number of cosets, whereas $[W':W]$ increases the order of the lift.
Keeping these two effects separate gives the factor $s2^{s-1}$ in
Section~\ref{sec:induction}.

\subsection{Related work}

Hrushovski \cite[Corollary~4.18]{Hru} obtained subgroup control for
approximate subgroups of bounded exponent. Breuillard, Green and Tao
\cite{BGT} established the general structure theorem in terms of coset
nilprogressions. Tointon developed quantitative forms for nilpotent groups
\cite{Toin14,Toin21}. In the residually nilpotent setting, for elements of
order at most $m$, his theorem \cite[Theorem~1.5]{Toin19} covers a
$K$-approximate subgroup by $K^{35K^6+2}$ cosets of a subgroup contained
in its $((3m+2)K^6+2)$-nd power. That estimate is independent of the class.
Here we fix the class, obtain polynomial dependence on $K$ and impose an
order bound on the subgroup. Jing, Kong and Roy \cite[Theorem~1.3]{JKR}
address the related problem of bounding $|\langle A\rangle|$ from small
tripling in class two. A cover by cosets can be efficient even when the
subgroup generated by the set is large.

\section{A weighted estimate for biadditive maps}\label{sec:bilinear}

Let $b:X\times Y\to D$ be biadditive, where $X,Y,D$ are finite abelian
groups written additively. We seek large subgroups on which $b$ takes
values in a small subgroup of $D$. Equivalently, we may restrict the inputs
and then kill all remaining values by taking a quotient of the target.
An index in the inputs and an order in the target will have different
effects on a coset cover. The parameter $\lambda$ allows us to assign
different weights to these two quantities.

\begin{theorem}\label{thm:bilinear}
Let $\eta=\Pr_{x\in X,\,y\in Y}(b(x,y)=0)$ for independent uniform inputs.
For every real $\lambda\ge1$ there are subgroups $X_0\le X$, $Y_0\le Y$,
$D_0\le D$ such that
\begin{equation}\label{eq:weighted}
 b(X_0,Y_0)\subseteq D_0,\qquad
 [X:X_0][Y:Y_0]|D_0|^\lambda\le\eta^{-(\lambda+2)}.
\end{equation}
\end{theorem}

At $\lambda=1$ this gives an explicit cubic bound in Neumann's theorem
for bilinear maps, as formulated by Eberhard \cite[Theorem~2.2]{Eberhard}.
The argument uses no bound on the exponent. We adapt the averaging over
zero pairs in Lampert \cite[Lemmas~2.1--2.2]{Lampert} and the weighted
version in Moshkovitz and Zhu \cite[Lemma~6.2]{MZ}. The second step
compares two possible operations by counting the image of a pair of
homomorphisms.

Fix $\lambda\ge1$, write $b_x(y)=b(x,y)$ and put
\[
 r(x)=\log|\im b_x|,\qquad t(y)=\log|b(X,y)|,\qquad
 R(b)=\E_{x\in X}r(x).
\]
We use natural logarithms unless a base is indicated. The quantity $R(b)$
is zero precisely when $b$ is identically zero.

\begin{lemma}[Choosing the first subgroup]\label{lem:condition}
There is a subgroup $U\le X$ with
\[
 \log[X:U]+(1+\lambda)R(b|_{U\times Y})
       \le (2+\lambda)\log(1/\eta).
\]
\end{lemma}
\begin{proof}
Let $\Omega=\{(x,y):b(x,y)=0\}$, with the uniform distribution on
$\Omega$. Each $x$ occurs in $|Y|/\exp(r(x))$ pairs. Consequently
\[
 \E_{\Omega}\exp(r(x))=\frac{|X||Y|}{|\Omega|}=\eta^{-1},
 \qquad \E_{\Omega}\exp(t(y))=\eta^{-1}.
\]
Jensen's inequality bounds each of $\E_{\Omega}r(x)$ and
$\E_{\Omega}t(y)$ by $\log(1/\eta)$. Conditional on $y$, the first
coordinate is uniform on $U_y=\ker b(\,\cdot\,,y)$, and
$t(y)=\log[X:U_y]$. Averaging $t(y)+(1+\lambda)r(x)$ first over this
kernel, then over $y$ with its marginal distribution on $\Omega$, gives
the assertion for at least one $U_y$.
\end{proof}

\begin{lemma}[Restricting the second input or factoring the target]\label{lem:drop}
For every $b$ there are subgroups $V\le Y$ and $B\le D$ such that
\[
 b(X,V)\subseteq B,\qquad
 \log[Y:V]+\lambda\log|B|\le(1+\lambda)R(b).
\]
\end{lemma}
\begin{proof}
We induct on $|Y||D|$. If $b=0$, take $V=Y$ and $B=\{0\}$.
Otherwise choose $x_0\in X$ with $f=b_{x_0}\ne0$. Put
$K_0=\ker f$, $I=\im f$ and $T=\log|I|=\log[Y:K_0]>0$.
Let $b_1$ be the restriction to $X\times K_0$ and let $b_2$ be the
composition of $b$ with $D\to D/I$. We claim that
\begin{equation}\label{eq:drop}
 2R(b)\ \ge\ T+R(b_1)+R(b_2).
\end{equation}

To see this, fix $x$ and write $g=b_x$. The subgroup
$J=\{(f(y),g(y)):y\in Y\}$ of $D\times D$ projects onto $I$ with
kernel $\{0\}\times g(K_0)$. Hence $|J|=|I||g(K_0)|$.
Addition on $J$ has image $\im(f+g)$ and its kernel lies in
$\{(z,-z):z\in I\cap\im g\}$. It follows that
\begin{align*}
 |\im(f+g)|\,|\im g|
   &\ge |I|\,|g(K_0)|\,\frac{|\im g|}{|I\cap\im g|}\\
   &= |I|\,|g(K_0)|\,|(\im g+I)/I|.
\end{align*}
Take logarithms and average over $x$. The two terms on the left both
average to $R(b)$, since $f+g=b_{x_0+x}$ and translation preserves the
uniform distribution. This proves \eqref{eq:drop}.

The two decreases $R(b)-R(b_1)$ and $R(b)-R(b_2)$ therefore sum to at
least $T$. Hence at least one of the following two inequalities holds.
\begin{align}
 (1+\lambda)\bigl(R(b)-R(b_1)\bigr)&\ge T,\label{eq:rest}\\
 (1+\lambda)\bigl(R(b)-R(b_2)\bigr)&\ge\lambda T.\label{eq:quot}
\end{align}
In case \eqref{eq:rest}, apply induction to $b_1$. Returning to $Y$
adds $T$ to the logarithm of the index, since $[Y:V]=[Y:K_0][K_0:V]$.
In case \eqref{eq:quot}, apply induction to $b_2$ and take the full
preimage in $D$ of the resulting output subgroup. Its order is multiplied
by $|I|$, adding $\lambda T$ to the weighted logarithm. Each operation
strictly decreases $|Y||D|$, and the respective inequality gives the
claimed bound.
\end{proof}

\begin{proof}[Proof of Theorem~\ref{thm:bilinear}]
Take $X_0=U$ from Lemma~\ref{lem:condition} and apply
Lemma~\ref{lem:drop} to $b|_{U\times Y}$. Adding the logarithm of
$[X:U]$ to the latter estimate and exponentiating gives
\eqref{eq:weighted}.
\end{proof}

\subsection{A consequence for trilinear forms}

The counting argument also has a finite-field interpretation. We record
it separately because it explains the exponent three at $\lambda=1$.
For a trilinear form $\tau:U\times V\times L\to\F_q$ on finite-dimensional
spaces, the slice rank $\srk(\tau)$ is the minimum number of summands
writing $\tau$ as a sum of products of a linear form in one variable and a
bilinear form in the other two. Its analytic rank is
\[
 \ark(\tau)=-\log_q\Pr_{u,v}\bigl(\tau(u,v,\,\cdot\,)=0\bigr).
\]
This agrees with the character-average definition by orthogonality in
the last variable.

\begin{cor}\label{cor:slice}
Every such form satisfies $\srk(\tau)\le3\ark(\tau)$.
\end{cor}
\begin{proof}
Apply Theorem~\ref{thm:bilinear} with $\lambda=1$ to
$b(u,v)=\tau(u,v,\,\cdot\,)\in L^*$. All subgroups in the construction
are $\F_q$-subspaces, since they arise from kernels, images and preimages
of linear maps. Thus $\tau$ vanishes on $U_0\times V_0\times D_0^\perp$,
and taking logarithms to base $q$ gives
\[
 \operatorname{codim}U_0+\operatorname{codim}V_0+
 \operatorname{codim}D_0^\perp\le 3\ark(\tau).
\]
Choose bases extending bases of these subspaces. Every nonzero coefficient
has at least one index outside its designated subspace. Group coefficients
by the first such coordinate and its index. Each group gives one slice,
so the sum of the codimensions bounds the slice rank.
\end{proof}

This elementary proof implies the estimate asked for in
\cite[Question~2.4]{Lampert}. For comparison, \cite[Corollary~1.5]{MZ}
gives the factor $3+2/(q-1)$. The proof of the group theorem will use
the weighted estimate itself.

\section{Lowering the nilpotency class}\label{sec:class}

We use $[x,y]=x^{-1}y^{-1}xy$ and
$\gamma_1(E)=E$, $\gamma_{i+1}(E)=[\gamma_i(E),E]$.
Thus $\cl(E)\le s$ means $\gamma_{s+1}(E)=1$. We use the standard
commutator inclusion $[\gamma_i(E),\gamma_j(E)]\le\gamma_{i+j}(E)$.
For $D=\gamma_{s-1}(E)$ the commutators $[D,E]$ are central if
$\cl(E)\le s$. Our first task is to convert an index measured in $D$
into an index measured in $E$.

\begin{lemma}\label{lem:class}
Suppose $E$ is finite of class at most $s$, where $s\ge2$, and
$D=\gamma_{s-1}(E)$. There is a normal subgroup $J\trianglelefteq E$ with
\[
 C_E(D)\le J,\qquad \gamma_s(J)=1,\qquad
 [E:J]\le[D:D\cap Z(E)].
\]
\end{lemma}
\begin{proof}
For $U\le E$ write $D_U=\gamma_{s-1}(U)$ and
$\mu(U)=[D_U:D_U\cap Z(E)]$. We keep the ambient centre fixed throughout.
If $\gamma_s(U)\ne1$, choose a nonzero character
$\chi:\gamma_s(U)\to\mathbb Q/\Z$. Such a character exists because
$\gamma_s(U)$ is finite abelian. The pairing
\[
 (d,u)\longmapsto\chi([d,u]),\qquad d\in D_U,\quad u\in U,
\]
is a homomorphism in each variable, by centrality of $[D_U,U]$.
It is nonzero since the indicated commutators generate $\gamma_s(U)$.
Let $R\le D_U$ and $V\le U$ be its left and right kernels, respectively.
Each is normal in its own group, being an intersection of kernels of
homomorphisms.
Each of $D_U/R$ and $U/V$ embeds into the character group of the other.
Both are therefore abelian, and finite abelian duality gives
\begin{equation}\label{eq:dual}
 [D_U:R]=[U:V]>1.
\end{equation}

We claim that $D_V\le R$. Since $\ker\chi\le\gamma_s(U)\le Z(U)$,
we can work in $U/\ker\chi$. Write $U,V$ for the images in this
paragraph. The definition of $V$ gives
$[\gamma_{s-1}(U),V]=1$. We move one commutator at a time from the first
entry to the second, proving
\begin{equation}\label{eq:move}
 [\gamma_{s-j}(U),\gamma_j(V)]=1\quad(1\le j\le s-1).
\end{equation}
The case $j=1$ is the starting identity. If $j<s-1$, set
$L=\gamma_{s-j-1}(U)$ and $M=\gamma_j(V)$. Then
\[
 [[L,M],V]\le[\gamma_{s-1}(U),V]=1,\qquad
 [[V,L],M]\le[\gamma_{s-j}(U),\gamma_j(V)]=1.
\]
The three-subgroup lemma gives $[[M,V],L]=1$, the next instance of
\eqref{eq:move}. At $j=s-1$ this says that $D_V$ centralizes $U$ modulo
$\ker\chi$, proving the claim in the original group. When $s=2$ the
starting identity is already the last one.

Since $D_U\cap Z(E)\le R$, the claim and \eqref{eq:dual} imply
\[
 \mu(V)\le[R:R\cap Z(E)]
          =\frac{\mu(U)}{[U:V]}.
\]
Starting from $E$, replace $U$ by $V$ until $\gamma_s(U)=1$. The positive
integer $\mu(U)$ strictly decreases at every replacement, and multiplying
the inequalities gives $[E:J]\le\mu(E)$ for the final subgroup $J$.
At each stage $D_U\le D$, so every element of $C_E(D)$ present in $U$
belongs to $V$. Thus $C_E(D)\le J$. Finally,
$[D,[E,E]]\le\gamma_{s+1}(E)=1$, so $[E,E]\le J$ and $J$ is normal.
\end{proof}

\begin{example}[Sharpness of the index]\label{ex:index}
Take $s\ge3$, a prime $p>s$, and a single nilpotent Jordan block $T$
on $V=\F_p^s$. In $E=V\rtimes C_p$ let a generator act by $1+T$.
This defines an action since $(1+T)^p=1+T^p=1$.
Commuting with the generator takes each $T^iV$ onto $T^{i+1}V$,
so $\gamma_j(E)=T^{j-1}V$ for $2\le j\le s+1$.
The penultimate term has order $p^2$, and its intersection with the
centre is $\ker T$, of order $p$. Every subgroup of smaller class is
proper and has index at least $p$. The abelian subgroup $V$ realizes
this index.
\end{example}

\subsection{From commuting probability to a smaller class}

Detomi and Shumyatsky \cite[Theorem~1.4]{DS} relate the relative
commuting probability of a subgroup containing a lower central term to
the index of a normal subgroup and the size of its next lower central term.
For a central commutator subgroup, the following form controls a weighted
product of the two quantities.

\begin{prop}\label{prop:commute}
Let $E$ be finite of class at most $s$, where $s\ge2$, and suppose
$\gamma_{s-1}(E)\le N\trianglelefteq E$ and $[N,E]\le Z(E)$.
Given $W\le Z(E)$, put $\epsilon=\Pr_{n\in N,\,g\in E}([n,g]\in W)$.
For each $\lambda\ge1$ there are $F\trianglelefteq E$ and
$W\le W'\le[N,E]W$ such that
\begin{equation}\label{eq:commute}
 W'\le F,\qquad \gamma_s(F)\le W',\qquad
 [E:F][W':W]^\lambda\le\epsilon^{-(\lambda+2)}.
\end{equation}
\end{prop}
\begin{proof}
Pass first to $E/W$ and $NW/W$. Both quotient maps have equal-sized
fibres on their respective domains, so the new commuting probability
is $\epsilon$. Taking full preimages preserves the indices in
\eqref{eq:commute}. We may therefore assume $W=1$.

Since $[N,E]$ is central, the commutator gives a biadditive map
\[
 N/(N\cap Z(E))\ \times\ E/C_E(N)\ \longrightarrow\ [N,E].
\]
The first quotient is abelian because $[N,N]\le N\cap Z(E)$.
Every homomorphism $g\mapsto[n,g]$ kills $[E,E]$, whence
$[E,E]\le C_E(N)$ and the second quotient is abelian as well.
Theorem~\ref{thm:bilinear}, followed by taking preimages in the two
inputs, gives $N_0\le N$, $C_E(N)\le E_0\le E$ and $W'\le[N,E]$ with
\[
 [N_0,E_0]\le W',\qquad
 [N:N_0][E:E_0]|W'|^\lambda\le\epsilon^{-(\lambda+2)}.
\]
In particular $W'\le Z(E)\le E_0$.

We still have to ensure that the penultimate term of the subgroup we
keep commutes with that subgroup modulo $W'$. Write $D_0=\gamma_{s-1}(E_0)$,
$\bar E=E_0/W'$ and let $\bar D$ be the image of $D_0$ in $\bar E$.
Then $\bar D=\gamma_{s-1}(\bar E)$. Since $D_0\le N$ and $D_0\cap N_0$
has central image,
\[
 [\bar D:\bar D\cap Z(\bar E)]\le[D_0:D_0\cap N_0]\le[N:N_0].
\]
Apply Lemma~\ref{lem:class} in $\bar E$ and take the preimage $F$ in
$E_0$. We obtain $\gamma_s(F)\le W'$ and $[E_0:F]\le[N:N_0]$.
The image of $C_E(N)$ centralizes $\bar D$, so $C_E(N)\le F$ by the
same lemma. Hence $[E,E]\le F$, giving normality in $E$.
Multiplication of the indices proves \eqref{eq:commute}.
\end{proof}

\section{Induction with a fixed doubling parameter}\label{sec:induction}

A finite $K$-approximate subgroup is a symmetric set $Q$ containing $1$
such that $Q^2\subseteq XQ$ for some $X$ with $|X|\le K$.
The familiar observation that $Q^2\cap U$ is a $K^3$-approximate
subgroup for $U\le G$ would replace $K$ by $K^3$ at a recursive step.
We can retain $K$ by keeping track of the sets in a cover before
intersecting with $U$.

\subsection{A condition preserved under both operations}

For a finite symmetric set $S$ containing $1$, consider the following
condition, with $K\ge2$.
\begin{equation}\label{eq:pieces}
 \begin{gathered}
 \text{For }1\le j\le6,\quad S^j=\bigcup_{\nu=1}^{r_j}T_{j,\nu},
 \qquad r_j\le K^{2j-1},\\
 T_{j,\nu}^{-1}T_{j,\nu}\subseteq S\quad\text{for every }\nu .
 \end{gathered}
\end{equation}
The sets in a cover need not be disjoint. Only the first six powers
will be needed.

\begin{lemma}\label{lem:pieces}
If $Q$ is a finite $K$-approximate subgroup, then $S=Q^2$ satisfies
\eqref{eq:pieces}. The condition passes to $S\cap U$ for each subgroup
$U$, and to the image of $S$ under any homomorphism. It implies
$|S^j|\le K^{2j-1}|S|$ for $1\le j\le6$.
\end{lemma}
\begin{proof}
Iterating $Q^2\subseteq XQ$ covers $Q^{2j}$ by at most $K^{2j-1}$
left translates of $Q$. Intersect these translates with $Q^{2j}$.
Two elements $u,v$ in the same translate satisfy $u^{-1}v\in Q^2$.

For a subgroup $U$, intersect each $T_{j,\nu}$ with $(S\cap U)^j$.
The new differences lie in $S\cap U$. For a homomorphism, use the
images of the covering sets. Finally each nonempty $T_{j,\nu}$ has size
at most $|S|$, since left multiplication by the inverse of one of its
points embeds it into $S$.
\end{proof}

A consequence for $j=1$ will be useful twice. If $L\le G$ is finite, at least
$|S|/\NL(S,L)$ points of $S$ lie in some left $L$-coset. At least a
$1/K$ fraction of those points belong to a single $T_{1,\nu}$. Translate
them to the identity by the inverse of one of their number. The resulting
set lies in $S\cap L$, so
\begin{equation}\label{eq:cosetdensity}
 \frac{|S\cap L|}{|L|}\ge\frac{1}{K\vol(S,L)},\qquad
 \vol(S,L):=\frac{|SL|}{|S|}
            =\NL(S,L)\frac{|L|}{|S|}.
\end{equation}
The ratio $\vol(S,L)\ge1$ measures how much the union of the cosets
meeting $S$ exceeds $S$ in size. A large number of small cosets and a
small number of very large cosets can give the same ratio. We therefore
bound the ratio together with the number of cosets.

\subsection{The induction statement}

Fix $m$ and $\alpha$ as in Theorem~\ref{thm:transfer} and put $a=4\alpha$,
so $a\ge24$. If a finite set in an abelian group of exponent dividing
$m$ has doubling at most $K^3$, the abelian theorem covers it by at most
$(2K^3)^\alpha\le K^a$ cosets of a subgroup no larger than the set.
This is the only property of $\alpha$ needed in the induction.

\begin{prop}\label{prop:induction}
Let $G$ be finite of class at most $s$ and exponent dividing $m$.
Let $S=S^{-1}$ contain $1$ and satisfy \eqref{eq:pieces} with $K\ge2$.
For every $\lambda\ge1$ there is a subgroup $H\le G$ for which
\begin{equation}\label{eq:cost}
 \NL(S,H)\vol(S,H)^\lambda\le K^{f_s(\lambda)},
\end{equation}
where the functions $f_s$ are defined by
\begin{align}
 f_1(\lambda)&=a(1+\lambda),\notag\\
 f_s(\lambda)&=f_{s-1}(\lambda+2)+f_{s-1}(\lambda)+4a(\lambda+2)
 \qquad(s\ge2).\label{eq:recur}
\end{align}
In particular, $f_s(1)\le6as2^{s-1}$.
\end{prop}

\begin{proof}
For $s=1$, Lemma~\ref{lem:pieces} gives $|S^2|\le K^3|S|$.
The abelian theorem yields $H$ with $|H|\le|S|$ and
$\NL(S,H)\le K^a$. Thus $\vol(S,H)\le\NL(S,H)\le K^a$.
In this case we always choose the subgroup supplied by the abelian theorem.

Suppose $s\ge2$ and the proposition holds in class at most $s-1$ for
every weight. We first choose a subgroup in the quotient by the last
central term. The reason for using weight $\lambda+2$ there will become
apparent in \eqref{eq:combine}.

\medskip
\noindent\textbf{The projected set and the central intersection.}
Put $Z=\gamma_s(G)$, let $q:G\to G/Z$ be the quotient map, and write
$X=q(S)$. Since $Z$ is central and the quotient has class at most $s-1$,
induction gives $P\le G/Z$ such that, with $n_X=\NL(X,P)$ and
$v_X=\vol(X,P)$,
\begin{equation}\label{eq:first}
 n_Xv_X^{\lambda+2}\le K^{f_{s-1}(\lambda+2)}.
\end{equation}
In particular, for $s=2$ the base case gives $v_X\le K^a$.
Define
\[
 E=q^{-1}(P),\qquad D=\gamma_{s-1}(P),\qquad N=q^{-1}(D).
\]
The image of $\gamma_{s-1}(E)$ is $D$, so $N=\gamma_{s-1}(E)Z$.
Since $D\le Z(P)$, we have $[N,E]\le Z$. Commutators of lifts give
a well-defined map
\[
 \beta:D\times P\longrightarrow Z,\qquad (d,u)\longmapsto
 [\widetilde d,\widetilde u].
\]
Changing a lift by an element of $Z$ does not affect its commutator.
Centrality makes $\beta$ a homomorphism in each variable.

Now apply the abelian theorem to $Y=S\cap Z$. Lemma~\ref{lem:pieces}
gives $|Y^2|\le K^3|Y|$. We obtain $W\le Z$ with
\begin{equation}\label{eq:central}
 |W|\le |Y|,\qquad \NL(Y,W)\le K^a,\qquad
 \NL(S^6\cap Z,W)\le K^{11+a}.
\end{equation}
For the last inequality, intersect the pieces for $j=6$ with $Z$.
Each nonempty intersection lies in a translate of $Y$ by the difference
condition. The first two inequalities will control the order of the final
lift. The third bounds the number of possible commutator values modulo $W$.

\medskip
\noindent\textbf{The probability estimate.}
Set $B=X\cap P$ and $\delta=|B|/|P|$. Equation~\eqref{eq:cosetdensity}
applied in $G/Z$ gives $\delta\ge(Kv_X)^{-1}$. We claim that
\begin{equation}\label{eq:prob}
 \epsilon:=\Pr_{n\in N,\,g\in E}([n,g]\in W)
       \ \ge\ \frac{K^{-(2a+13)}}{v_X}.
\end{equation}
We may compute this probability on $D\times P$ using $\beta$, because
the maps from $N$ and $E$ onto $D$ and $P$ have constant fibre size.

For $s\ge3$ the map $\beta$ is trivial on $D\times D$. Indeed,
$[N,N]\le\gamma_{2s-2}(E)=1$, since $2s-2\ge s+1$.
Let $\pi:P\to P/D$ and put $\rho=|\pi(B)|/|P/D|$.
Among the $D$-cosets meeting $B$, one has at least
$|B|/|\pi(B)|=(\delta/\rho)|D|$ points of $B$. Multiplying that
intersection on the left by the inverse of one of its points gives
$R\subseteq B^{-1}B\cap D$ with $|R|/|D|\ge\delta/\rho$.

Each $d\in R$ has a lift in $S^2\cap N$ and each $u\in B$ a lift in
$S\cap E$. The commutator word therefore lies in $S^6\cap Z$.
For fixed $d\in R$ the homomorphism
\[
 \phi_d:P\longrightarrow Z/W,\qquad u\longmapsto\beta(d,u)W
\]
takes at most $K^{11+a}$ values on $B$ by \eqref{eq:central}.
It is constant on $D$-cosets, so the same bound holds on $BD$, of
density $\rho$ in $P$. Since its nonempty fibres are cosets of its
kernel, $|\ker\phi_d|/|P|\ge\rho K^{-11-a}$. Averaging over $d$ gives
\[
 \epsilon\ge \frac{\delta}{\rho}\,\rho K^{-11-a}
             =\delta K^{-11-a}\ge K^{-12-a}/v_X .
\]
The cancellation of $\rho$ matters here. It leaves one power of $v_X$
in the denominator, regardless of how $B$ is distributed among $D$-cosets.

For $s=2$ we have $D=P$. Use $B$ in both variables.
Then $\beta(B,B)\subseteq S^4\cap Z\subseteq S^6\cap Z$, so the same
fibre count on $B$ gives
\[
 \epsilon\ge\delta^2K^{-11-a}
       \ge K^{-13-a}v_X^{-2}\ge K^{-13-2a}v_X^{-1},
\]
where the last step uses $v_X\le K^a$ from the abelian case. This
establishes \eqref{eq:prob} in all classes.

\medskip
\noindent\textbf{The second quotient and the coset count.}
Proposition~\ref{prop:commute} gives $W\le W'\le Z$ and
$W'\le F\trianglelefteq E$ such that $\cl(F/W')\le s-1$ and
\begin{equation}\label{eq:ij}
 i j^\lambda\le K^{(2a+13)(\lambda+2)}v_X^{\lambda+2},
 \qquad i=[E:F],\quad j=[W':W].
\end{equation}
Write $C=S\cap F$ and let $\bar C$ be its image in $F/W'$.
Lemma~\ref{lem:pieces} applies first to the intersection and then to
the quotient. Induction at weight $\lambda$ gives $\bar H\le F/W'$
with
\begin{equation}\label{eq:second}
 n_Cv_C^\lambda\le K^{f_{s-1}(\lambda)},\qquad
 n_C=\NL(\bar C,\bar H),\quad v_C=\vol(\bar C,\bar H).
\end{equation}
Take $H$ to be the preimage of $\bar H$ in $F$. Put $r=\NL(S,F)$.
Each left $E$-coset splits into $i$ left $F$-cosets, so $r\le n_X i$.
Within a fixed left $F$-coset, the points from each of the at most
$K$ pieces covering $S$ lie in a translate of $C$. Indeed their pairwise
differences lie in both $S$ and $F$. As $C$ meets exactly $n_C$ left
$H$-cosets, we have
\begin{equation}\label{eq:count}
 n:=\NL(S,H)\le Krn_C\le K n_X i n_C .
\end{equation}

\medskip
\noindent\textbf{The order of the lift.}
To estimate $\vol(S,H)$, we need the factor $r$ in the first inequality
of \eqref{eq:count}. Choose a $W$-coset containing at least $K^{-a}|Y|$
points of $Y$, using \eqref{eq:central}. Translate the intersection by
the inverse of one of its points to obtain
\[
 T\subseteq S^2\cap W,\qquad |T|\ge K^{-a}|Y|\ge K^{-a}|W|.
\]
Take one $u\in S$ in each of the $r$ left $F$-cosets that meet $S$,
and one $c\in C$ above each element of $\bar C$. All the sets $ucT$
are disjoint. Different $u$ give different $F$-cosets, and for fixed $u$
different $c$ give different $W'$-cosets since $T\subseteq W'$.
All lie in $S^4$, giving
\begin{equation}\label{eq:pack}
 r|\bar C||T|\le |S^4|\le K^7|S|.
\end{equation}
As $|H|=|\bar H||W'|$, it follows that
\begin{equation}\label{eq:volume}
 \vol(S,H)\le K v_C\,\frac{r|\bar C||W'|}{|S|}
          \le K^{a+8}j v_C .
\end{equation}
Packing all $r$ cosets in \eqref{eq:pack} removes the index $i$ from
this bound. In particular we never have to estimate the order of $Z$.

\medskip
\noindent\textbf{Combining the two inductions.}
Multiplying \eqref{eq:count} by the $\lambda$-th power of
\eqref{eq:volume} and substituting \eqref{eq:ij} yields
\begin{align}
 n\vol(S,H)^\lambda
 &\le K^{1+(a+8)\lambda} n_X\, i j^\lambda\, n_Cv_C^\lambda
 \notag\\
 &\le K^{1+(a+8)\lambda+(2a+13)(\lambda+2)}
       \bigl(n_Xv_X^{\lambda+2}\bigr)\bigl(n_Cv_C^\lambda\bigr).
 \label{eq:combine}
\end{align}
These are precisely the two quantities controlled by \eqref{eq:first}
and \eqref{eq:second}. Since $a\ge24$, the exponent outside the
parentheses is at most $4a(\lambda+2)$. This proves \eqref{eq:cost}
with the recurrence \eqref{eq:recur}.

Finally set $g_s(\lambda)=f_s(\lambda)+4a\lambda$. Then
\[
 g_1(\lambda)=a(1+5\lambda),\qquad
 g_s(\lambda)=g_{s-1}(\lambda+2)+g_{s-1}(\lambda).
\]
The functions are affine. The two evaluations on the right have mean
$g_{s-1}(\lambda+1)$, so $g_s(\lambda)=2^{s-1}a(1+5(\lambda+s-1))$.
In particular $f_s(1)\le2^{s-1}a(1+5s)\le6as2^{s-1}$.
\end{proof}

\section{From small products to a subgroup of the required size}\label{sec:products}

A finitely generated nilpotent group of exponent dividing $m$ is finite.
Indeed, if it has $r$ generators, its $i$-th lower central factor is
abelian of exponent dividing $m$ and generated by at most $r^i$ elements,
the images of weight-$i$ commutators in these generators. This follows by
expanding commutators modulo the next lower central term. Each factor is
therefore finite, and there are at most $s$ of them. We may work throughout
in $\langle A\cup B\rangle$ for the two-set theorem and in $\langle A\rangle$
for the one-set theorem.

\begin{lemma}[Reducing the order]\label{lem:trim}
Let $H$ be a finite nilpotent group of exponent dividing $m$, and
$b\ge1$. There is $H_0\le H$ with
\[
 |H_0|\le b,\qquad [H:H_0]\le p_m\max\{1,|H|/b\}.
\]
\end{lemma}
\begin{proof}
Every maximal subgroup of $H$ has prime index. Indeed $H$ is the direct
product of its Sylow subgroups, and each subgroup splits into its Sylow
components by taking powers of its elements. Maximality leaves exactly
one component proper, of prime index in the corresponding finite
$p$-group. This prime divides $m$ by Cauchy's theorem. If $|H|>b$,
descend along maximal subgroups until first reaching order at most $b$.
The last order exceeds $b/p_m$. If $|H|\le b$, take $H_0=H$.
\end{proof}

\begin{proof}[Proof of the bound \eqref{eq:transfer}]
Tao's product-set theorem \cite[Theorem~4.6]{Tao}, applied with counting
measure, gives an absolute $c\ge1$ such that for $M=(2K)^c$ there are
a finite $M$-approximate subgroup $Q$ and a set $U$ with
\begin{equation}\label{eq:tao}
 A\subseteq UQ,\qquad B\subseteq QU,\qquad
 |U|\le M,\qquad |Q|\le M\sqrt{|A||B|}.
\end{equation}
Here $K\ge1$ since $|AB|\ge\max\{|A|,|B|\}$. To match our convention
that $1\in Q$, we may adjoin the identity to the symmetric set $Q_0$
given by Tao. Indeed, if $Q_0^2\subseteq XQ_0$, then $Q=Q_0\cup\{1\}$
satisfies $Q^2\subseteq (X\cup\{1\})Q$. Increasing $c$ absorbs both
extra elements and the absolute constants in Tao's theorem.

Put $S=Q^2$. Then $Q\subseteq S$, $|S|\le M|Q|$, and
Lemma~\ref{lem:pieces} gives \eqref{eq:pieces} with $M$ in place of $K$.
Apply Proposition~\ref{prop:induction} at $\lambda=1$. The resulting
subgroup $H$ satisfies
\[
 n v\le M^{f_s(1)},\qquad
 n=\NL(S,H)=\NR(S,H),\qquad v=\vol(S,H)=n|H|/|S|.
\]
The equality of the two counts follows by inversion, since $S=S^{-1}$.
Both $n$ and $v$ are at least one. By \eqref{eq:tao}, $A$ meets at most
$Mn$ left $H$-cosets and $B$ meets at most $Mn$ right $H$-cosets.

Let $b=\min\{|A|,|B|\}$. The inequalities
$\max\{|A|,|B|\}\le |AB|\le K\sqrt{|A||B|}$ give
$\sqrt{|A||B|}\le Kb$, so $|S|\le M^2Kb$.
Refine both covers using Lemma~\ref{lem:trim}. Each count is at most
\begin{align*}
 Mn[H:H_0]
 &\le p_m M\max\{n,v|S|/b\}\\
 &\le p_m K M^{f_s(1)+3}.
\end{align*}
With $a=4\alpha$ we have $f_s(1)\le24\alpha s2^{s-1}$.
Also $p_m\le m\le2^\alpha$. Thus the last display is bounded by
$(2K)^{C_3\alpha s2^{s-1}}$ for an absolute $C_3$.

Choose $C_1\ge3C_3$. For $K\ge\sqrt2$, the inequality $2K\le K^3$
now gives $K^d$ with $d=C_1\alpha s2^{s-1}$. This proves
\eqref{eq:transfer} and the pure power bound in that range.
The next section supplies the stated uniform prefactor for smaller $K$.
\end{proof}

\section{Sharp covering numbers near one}\label{sec:small}

We give the exact worst case with the order constraint in force. Here
$K$ is an upper bound on the ratio, so examples with ratios approaching
a threshold from above apply to every $K$ strictly above that threshold.

\begin{prop}\label{prop:sharp}
Fix $m,s$ and write $p=p_m$. For the two-set problem in
Theorem~\ref{thm:transfer}, the least universal bound on
$\max\{\NL(A,H),\NR(B,H)\}$ with $|H|\le\min\{|A|,|B|\}$ is
\[
 \begin{cases}
  1  & K=1,\\
  p  & 1<K\le\sqrt2,\\
  2p & \sqrt2<K<3/2 .
 \end{cases}
\]
If $A=B$, the least bound is $1$ at $K=1$ and $p$ for all $1<K<3/2$.
In this last range one coset on each side suffices with $|H|\le K|A|$.
\end{prop}

\begin{proof}
Write $a_0=|A|$, $b_0=|B|$ and $c_0=|AB|$. We may assume $a_0\ge b_0$,
by replacing $(A,B)$ with $(B^{-1},A^{-1})$ if necessary. Inversion
exchanges left and right cosets of the same subgroup.
For $K<3/2$ we have
\[
 c_0<\tfrac32\sqrt{a_0b_0}\le a_0+\tfrac12 b_0 ,
\]
where the second inequality follows from
$(\sqrt{a_0}-\sqrt{b_0})(\sqrt{a_0}-\tfrac12\sqrt{b_0})\ge0$.

Take $z\in B$, put $S=Bz^{-1}$ and $L=\langle S\rangle$.
Olson's theorem \cite[Theorem~1]{Olson} says that when $1\in S$, either
$AS^2=AS$ or $|AS|\ge |A|+|S|/2$. The latter is excluded by the displayed
inequality. Since $L$ is finite, the powers of $S$ exhaust $L$.
It follows that $AS=AL$. Therefore
\begin{equation}\label{eq:olson}
 B\subseteq Lz,\qquad AB=ALz,\qquad
 c_0=r|L|,\qquad r=\NL(A,L).
\end{equation}
Since $a_0\le c_0\le K\sqrt{a_0b_0}$, we have $a_0\le K^2b_0$
and hence $c_0\le K^2b_0$. Thus $b_0\le|L|$ gives
$r\le c_0/b_0\le K^2<9/4$, so $r=1$ or $2$.

If $K=1$, these inequalities give $r=1$ and $|L|=b_0$.
For $1<K\le\sqrt2$, the case $r=2$ forces $|L|=b_0$ and the two
cosets suffice since $p\ge2$. When $r=1$, we have $|L|\le2b_0$.
If $|L|>b_0$ take one maximal subgroup. Its index lies between $2$
and $p$, so it meets the order constraint and at most $p$ cosets are
needed on either side.

For $\sqrt2<K<3/2$ and $r=2$, we have $|L|<9b_0/8$. Again at most
one maximal-subgroup step is necessary, giving at most $2p$ cosets.
If $r=1$, then $|L|<9b_0/4$. A first step can leave the order above
$b_0$ only if its index is two. A second step then suffices and the
total index is at most $2p$.

For $B=A$, equation~\eqref{eq:olson} forces $r=1$ because
$|L|\ge |A|$ and $|A^2|<3|A|/2$. In this case $A\subseteq zL$ and
$A\subseteq Lz$, and $|L|=|A^2|\le K|A|$. This is the one-coset
conclusion of Freiman's $3/2$-theorem \cite{Freiman}. At most one
maximal-subgroup step restores $|H|\le |A|$.

\medskip
\noindent\textit{Examples attaining the bounds.}
For $1<K<3/2$, take $G=\F_p^n$ and $A=B=G\setminus\{0\}$ with $n\ge2$.
Then $A+A=G$ since $|A|>|G|/2$. The ratio $p^n/(p^n-1)$ tends to one.
A subgroup of order at most $|A|$ has order at most $p^{n-1}$, so
$\lceil(p^n-1)/p^{n-1}\rceil=p$ cosets are necessary.

For $\sqrt2<K<3/2$, take a hyperplane $L\le\F_p^{n+1}$, write
$h=|L|=p^n$, and choose $x\notin L$. Set
\[
 A=L\cup(x+L),\qquad B=L\setminus\{0\}.
\]
Here $A+B=A$ and the ratio $\sqrt{2h/(h-1)}$ tends to $\sqrt2$ from
above. A subgroup of order at most $h-1$ has order at most $h/p$,
so covering $A$ requires at least $2p$ cosets. Both examples are
abelian of exponent dividing $m$.
\end{proof}

\begin{proof}[Completion of Theorems~\ref{thm:transfer} and~\ref{thm:main}]
For $K<\sqrt2$, Proposition~\ref{prop:sharp} gives the bound $p_m$,
and hence $p_mK^d$. Section~\ref{sec:products} treats $K\ge\sqrt2$.
This completes Theorem~\ref{thm:transfer}. Set $B=A$ and use
Theorem~\ref{thm:ggmt}, enlarging $C_0$ so that $C_0m^3$ meets the
lower bound on $\alpha$. Proposition~\ref{prop:sharp} gives all
remaining assertions of Theorem~\ref{thm:main}.
\end{proof}

\section*{AI Use Declaration}
The author used an LLM as a brainstorming aid while exploring approaches
to the proof and for light editorial assistance.
The author independently verified all mathematical arguments, proofs,
and references and takes full responsibility for the content of this paper.

\end{document}